\documentclass[11pt]{amsart}
\usepackage[T1]{fontenc}
\usepackage[utf8]{inputenc}
\usepackage{lmodern,amsmath,amssymb,amsthm,mathtools}
\usepackage[letterpaper,margin=28mm]{geometry}
\usepackage{microtype,xcolor,tikz,placeins}
\usetikzlibrary{calc}
\usepackage[hidelinks]{hyperref}
\usepackage{cleveref}

\newtheorem{theorem}{Theorem}[section]
\newtheorem{lemma}[theorem]{Lemma}
\newtheorem{corollary}[theorem]{Corollary}
\theoremstyle{definition}
\newtheorem{definition}[theorem]{Definition}
\newtheorem{assumption}[theorem]{Assumption}
\theoremstyle{remark}
\newtheorem{remark}[theorem]{Remark}
\newcommand{\TC}{\mathrm{TC}}

\newcommand{\E}{\mathbb E}
\newcommand{\N}{\mathbb N}
\newcommand{\R}{\mathbb R}

\newcommand{\ind}{\mathbf 1}
\newcommand{\one}{\ind}
\DeclareMathOperator{\dist}{dist}

\title{Transportation cost spaces on Laakso graphs have uniform cotype 2}

\author[S.~J.~Dilworth]{Stephen J.~Dilworth}
\address{Stephen J.~Dilworth, Department of Mathematics, University of South Carolina,
Columbia, SC 29208, USA}
\email{dilworth@math.sc.edu}

\author[W.~B.~Johnson]{William B.~Johnson}
\address{William B.~Johnson, Department of Mathematics\\Texas A\&M University\\College
Station, TX~77843, USA}
\email{johnson@math.tamu.edu}

\author[D.~Kutzarova]{Denka Kutzarova}
\address{Denka Kutzarova, Department of Mathematics, University of Illinois
Urbana-Champaign, Urbana, IL 61801, USA; Institute of Mathematics and Informatics,
Bulgarian Academy of Sciences, Sofia, Bulgaria}
\email{denka@illinois.edu}

\author[M.~Ostrovskii]{Mikhail Ostrovskii}
\address{Mikhail Ostrovskii, Department of Mathematics and Computer Science, St. John's
University, 8000 Utopia Parkway, Queens, NY 11439, USA}
\email{ostrovsm@stjohns.edu}

\author[Th.~Speckhofer]{Thomas Speckhofer}%
\address{Thomas Speckhofer, Department of Mathematics, Texas A\&M University, College
Station, TX~77843, USA}
\email{speckhofer@tamu.edu}

\date\today



\thanks{The first author was supported by Simons Foundation Collaboration Grant No.
849142.  The third author was supported by Simons Foundation Collaboration Grant No.
636954. The fifth author was supported by the Austrian Science Fund~(FWF), project
10.55776/J5020.}

\begin{document}
\begin{abstract}

We prove that the transportation cost spaces on Laakso graphs have cotype~$2$ with a
uniform constant. The same bound holds for a larger class of graphs built inductively
from single edges by repeatedly joining two graphs in series or in parallel. We also construct a monotone basis for the transportation cost space of every graph in this class.

\end{abstract}
\maketitle

\noindent\textbf{Declaration on the use of generative AI.}
The authors used OpenAI’s GPT-6.2 Astra and Sol during exploratory work, which followed
the plan designed by the authors, and also in preparing preliminary proof drafts,
editorial tasks, and the creation of figures.  All proofs of the current version were
written and verified by the authors.

\tableofcontents

\section{Introduction}

\subsection{Motivation}

Transportation cost is a very important notion in many contexts. For example, the transportation cost of the difference between two probability measures on a finite metric space is called \emph{earth mover distance} \cite{RTG00} and is used as the main tool for measuring distances between images. It is also used in other similar contexts. To develop fast approximate methods for estimating earth mover distances, low-distortion embeddings of transportation cost spaces into $L_1$ are used \cite{IT03, NS07}. This resulted in interest in the geometry of finite-dimensional transportation cost spaces \cite{Bou86, KN06, NS07, DKO20, DKO21, BGS23, GO26, GO26arXiv, DKOS26}. Also, results on the geometry of transportation cost spaces \cite{DKOS26}, found applications in classical problems of Banach space theory going back to \cite{LP68}.

In \cite{DKOS26}, problems similar to the ones considered in this paper were studied for diamond graphs. It was natural to consider Laakso graphs and their generalizations separately, because it is more convenient (both for us and readers) to present the theory for diamond graphs first, and then to use it as a black box for Laakso graphs and their generalizations. Note also that in the history of the subject, it was usually natural to consider diamond graphs and Laakso graphs in two steps; see pairs (\cite{DKO20}, \cite{DKO21}) and (\cite{BGS23}, \cite{GO26arXiv}). Also, in \cite{GO26arXiv}, the result for Laakso graphs relies on additional theory that was not needed for diamond graphs.

\subsection{Definitions and main results}

All spaces are assumed to be real. We write $\N_0=\{0,1,2,\ldots\}$ and
$\N=\{1,2,\ldots\}$. By a graph we mean a finite, connected and undirected graph $G =
(V(G),E(G))$ without loops. We also allow multigraphs, i.e., several edges may have the
same endpoints. Each edge $e\in E(G)$ has a length $\ell_e>0$. A simple path is a finite
sequence $v_0,e_1,v_1,\dots,e_r,v_r$ with pairwise distinct vertices $v_i\in V(G)$,
where for each $i=1,\dots,r$, the edge $e_i\in E(G)$ joins $v_{i-1}$ and $v_i$. In
particular, if $r\ge1$, then $v_0\ne v_r$. The length of a path is defined as
$\sum_{i=1}^r\ell_{e_i}$. For vertices $v,w\in V(G)$, the distance $d_G(v,w)$ is the
minimum length of a path from $v$ to $w$.

For a metric space $(M,d)$, the transportation cost space $\TC(M)$ is the completion of
the finitely supported real measures on~$M$ of total mass zero under the norm
\begin{equation*}
  \|\mu\|_{\TC(M)}
  =\inf\left\{\sum_{i=1}^m |a_i|d(u_i,v_i):
        \mu=\sum_{i=1}^m a_i(\delta_{v_i}-\delta_{u_i})\right\},
\end{equation*}
where $\delta_x$ denotes the unit point mass at $x$. The infimum runs over all integers
$m\geq 0$, coefficients $a_1,\ldots,a_m\in\mathbb R$ and pairs $(u_i,v_i)\in M\times M$
satisfying the stated equality of measures. For $m=0$ both sums are zero. We write
$\TC(G)=\TC(V(G),d_G)$. By $d_G$, we always mean the shortest-path metric of the
graph~$G$, defined above.

The \emph{cotype~$2$ constant} $C_2(X)$ of a Banach space $X$ is the least $C\ge 0$ such
that for every $n\ge 1$, every family $(x_j)_{j=1}^n$ in $X$, and independent uniform
signs $(\varepsilon_j)_{j=1}^n$,
\begin{equation*}
  \Big(\sum_{j=1}^n\|x_j\|^2\Big)^{1/2}
  \le C\,\E\Big\|\sum_{j=1}^n\varepsilon_j x_j\Big\|.
\end{equation*}
If no such $C$ exists, put $C_2(X)=\infty$. We say that $X$ has \emph{cotype~$2$} if
$C_2(X)<\infty$. For background information about cotype, see \cite[Chapter~18]{G2007}.

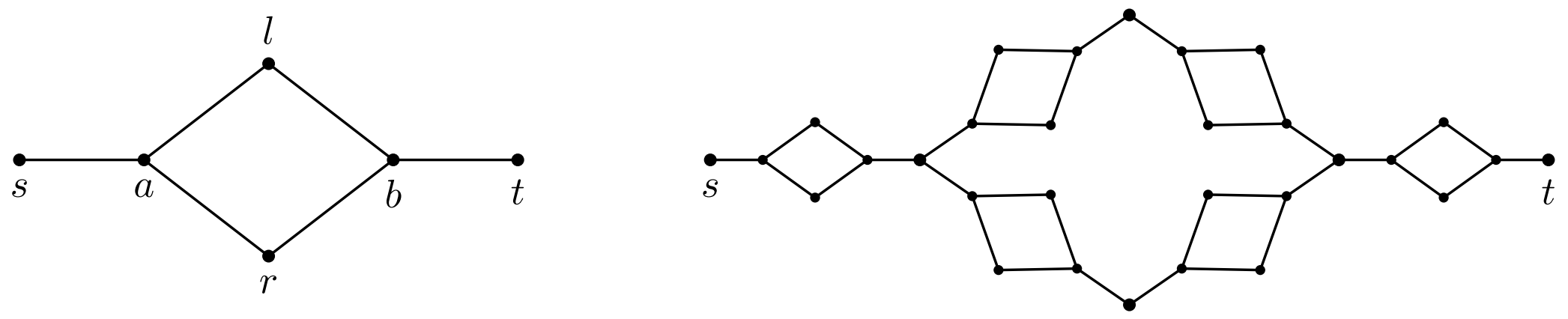
\begin{figure}[!ht]
  \centering
  \begin{tikzpicture}[line width=.65pt,every node/.style={font=\small}]
    \coordinate (s) at (0,0);
    \coordinate (a) at (1.1,0);
    \coordinate (r) at (2.2,-.85);
    \coordinate (l) at (2.2,.85);
    \coordinate (b) at (3.3,0);
    \coordinate (t) at (4.4,0);
    \draw (s)--(a)--(r)--(b)--(t) (a)--(l)--(b);
    \foreach \v/\position in {s/below,a/below,r/below,l/above,b/below,t/below}{
      \fill (\v) circle[radius=1.6pt];
      \node[\position=1pt] at (\v) {$\v$};
    }

    \begin{scope}[xshift=6.1cm]
      \coordinate (S) at (0,0);
      \coordinate (A) at (1.85,0);
      \coordinate (R) at (3.7,-1.28);
      \coordinate (L) at (3.7,1.28);
      \coordinate (B) at (5.55,0);
      \coordinate (T) at (7.4,0);
      \foreach \start/\finish in {S/A,A/R,R/B,A/L,L/B,B/T}{
        \coordinate (first) at ($(\start)!.25!(\finish)$);
        \coordinate (middle) at ($(\start)!.5!(\finish)$);
        \coordinate (last) at ($(\start)!.75!(\finish)$);
        \coordinate (upper) at ($(middle)!.36!90:(\finish)$);
        \coordinate (lower) at ($(middle)!.36!-90:(\finish)$);
        \draw (\start)--(first)--(upper)--(last)--(\finish)
              (first)--(lower)--(last);
        \foreach \v in {first,upper,lower,last}
          \fill (\v) circle[radius=1.25pt];
      }
      \foreach \v in {S,A,R,L,B,T}
        \fill (\v) circle[radius=1.6pt];
      \node[below=1pt] at (S) {$s$};
      \node[below=1pt] at (T) {$t$};
    \end{scope}
  \end{tikzpicture}
  \caption{The Laakso graphs $\mathcal{L}_1$ (left) and $\mathcal{L}_2$ (right).}
  \label{fig:laakso}
\end{figure}

The Laakso graph $\mathcal{L}_0$ consists of a single edge. To obtain
$\mathcal{L}_{k+1}$, replace each edge of $\mathcal{L}_k$ by a copy of the graph on the
left in Figure~\ref{fig:laakso}. This graph consists of a $4$-cycle with an edge
attached at each of two opposite vertices. We call the attached edges \emph{stems}, and
the two simple paths in the cycle between those vertices are called \emph{branches}.
Identify the two vertices of degree one in the copy with the endpoints of the replaced
edge. We call this copy the \emph{cell replacing the edge}. Every edge has length one.

Let $C_{\rm H}$ be the uniform cotype~$2$ bound for quotients of $L_1[0,1]$ by
subsequences of the Haar system given in \cite{DKOS26}.

\begin{theorem}\label{thm:laakso}
For every $n\in\N_0$, the transportation cost space $\TC(\mathcal{L}_n)$ has cotype~$2$
with constant at most $C_{\rm H}$.
\end{theorem}

The proof of Theorem~\ref{thm:laakso} also gives a monotone basis of
$\TC(\mathcal{L}_n)$ for each $n$ (Corollary~\ref{cor:laakso-monotone}). Recall that a
basis $(x_j)_{j=1}^m$ of a normed space is \emph{monotone} if $\|\sum_{j=1}^k a_j
x_j\|\le\|\sum_{j=1}^m a_j x_j\|$ for all $a_1,\ldots,a_m\in\R$ and $1\le k\le m$.

Our general cotype result will be proved for transportation cost spaces over graphs with
the following property.

\begin{definition}\label{def:path}
A graph $G$ with two distinguished vertices $s\ne t$ satisfies the equal-path condition
if every edge of $G$ belongs to some simple path from $s$ to $t$, and there exists $L>0$
such that every simple path from $s$ to $t$ has length $L$. In particular, $L=d_G(s,t)$.
\end{definition}

\begin{theorem}\label{thm:main}
If a graph $G$ satisfies the equal-path condition of Definition~\ref{def:path} for some
choice of distinguished vertices $s$ and $t$, then the transportation cost space
$\TC(G)$ has cotype~$2$ with constant at most $C_{\rm H}$.
\end{theorem}

As above, the proof also gives a monotone basis of $\TC(G)$ for this general class of graphs (Corollary~\ref{cor:general-monotone}). Examples include the diamond graphs, Laakso graphs, and, more generally, the recursive
graphs $B_n$ of Dilworth, Kutzarova and Ostrovskii \cite[Section~4.1]{DKO20} whenever
the graph used to replace each edge satisfies their condition~(a). The equal-path
condition also holds at every finite stage of the elementary developments of Gartland
and Ostrovskii~\cite[Section~4.2]{GO26arXiv}. Indeed, such a development starts with a
single edge and replaces one edge at a time by one or two paths (disjoint except at
their endpoints) connecting its vertices, and each path has the same length as the
replaced edge.

To define the cycle space of $G$, we need to fix an orientation, i.e., for each $e\in
E(G)$, we specify an ordered pair $(s_e,t_e)$, where $s_e$ is the initial vertex and
$t_e$ is the final vertex.

\begin{remark}\label[remark]{rem:orientation}
For a graph satisfying Definition~\ref{def:path}, the ordered pair $(s,t)$ yields a
natural orientation as follows. Note that every edge $e$ joining two vertices $v$ and
$w$ lies on a shortest path from $s$ to $t$. By taking initial segments of this path, we
obtain paths of minimum length from $s$ to $v$ and from $s$ to $w$, so
$|d_G(s,v)-d_G(s,w)|=\ell_e > 0$. Now we orient the edge $e$ towards the endpoint
farther from $s$. Using this convention, every simple path from $s$ to $t$ traverses its
edges in the chosen direction.
\end{remark}

\begin{definition}
Let $G$ be a graph. For $x=(x_e)_{e\in E(G)}\in\mathbb R^{E(G)}$, define
\begin{equation*}
  \|x\|_{1,\ell}=\sum_{e\in E(G)}\ell_e|x_e|.
\end{equation*}
The edge space $\ell_1(E(G),\ell)$ denotes $\mathbb R^{E(G)}$ with this norm. Moreover,
define the divergence map $\partial\colon\ell_1(E(G),\ell)\to\TC(G)$ by
\begin{equation*}
  \partial x=\sum_{e\in E(G)}x_e(\delta_{t_e}-\delta_{s_e}).
\end{equation*}
The cycle space of $G$ is defined as $Z(G)=\ker\partial$.
\end{definition}
Note that $(\partial x)(v)$ can be viewed as the net flow into a vertex $v$, i.e., the
total incoming flow minus the total outgoing flow. Thus, $\partial x=0$ means that the
total incoming and outgoing flows agree at each vertex $v$. The map $\partial$ induces a
surjective isometry
\begin{equation}\label{eq:tc}
  \ell_1(E(G),\ell)/Z(G)\longrightarrow\TC(G),
  \qquad x+Z(G)\longmapsto\partial x.
\end{equation}
This representation was proved by Ostrovskii for simple graphs with unit edge lengths
in~\cite[Proposition~10.10]{Ost13} (see also the proof following
equation~(3) in~\cite{DKO21}). The proofs also apply to weighted multigraphs.

Next, we introduce notation for dyadic intervals and functions on $[0,1)$. We put
$L_1=L_1[0,1)$ with the Lebesgue measure. We denote the collection of dyadic intervals
in $[0,1)$ by
\begin{equation*}
  \mathcal D=\left\{\left[\frac{i-1}{2^n},\frac{i}{2^n}\right):
               1\leq i\leq 2^n,\ i\in\mathbb N,\ n\in\mathbb N_0\right\}.
\end{equation*}
For $N\in\mathbb N_0$, let $\mathcal D_N=\{I\in\mathcal D:|I|\geq 2^{-N}\}$. For an
interval $I\in\mathcal D$, denote its left half by $I^+$ and its right half by $I^-$.
The Haar system $(h_I)_{I\in\mathcal D}$ is given by
\begin{equation*}
  h_I=\ind_{I^+}-\ind_{I^-},\qquad I\in\mathcal D,
\end{equation*}
where $\ind_A$ denotes the indicator function of $A$. For $N\in\mathbb N_0$, define
\begin{equation*}
  L_1^N=\operatorname{span}\bigl(\{\ind_{[0,1)}\}\cup
                          \{h_I:I\in\mathcal D_N\}\bigr).
\end{equation*}
Equivalently, $L_1^N$ consists of the functions constant on the dyadic intervals of
length $2^{-(N+1)}$.

In the proofs of our main results, we will use the following estimate for the cotype of
Haar quotients from \cite{DKOS26}: There is an absolute constant $C_{\rm H} > 0$ such
that, for every $N\ge0$ and $\mathcal A\subseteq\mathcal D_N$, if $Y =
\operatorname{span}\{h_I:I\in\mathcal A\}$, then
\begin{equation}\label{eq:haar}
  C_2\big(L_1^N/Y\big)\le C_{\rm H}.
\end{equation}
To use this result, we embed the edge space of a graph $G$ into $L_1$. Moreover, we
choose a basis of the cycle space $Z(G)$, and from its image in $L_1$, we construct a
suitable space $Y$ to apply~\eqref{eq:haar}. We first give a direct proof of our main
result for Laakso graphs (Theorem~\ref{thm:laakso}) to illustrate the main ideas of the
proof. In this case, each basis vector of $Z(G)$ maps to a multiple of a single Haar
function, and we can take $Y$ to be their linear span. For a general graph satisfying
Definition~\ref{def:path}, a basis vector may map to a multiple of a sum of Haar
functions with disjoint supports. In Section~\ref{sec:general-cotype}, we show how an
averaging argument via a conditional expectation allows us to apply~\eqref{eq:haar} in
this setting.

\section{The proof for Laakso graphs}\label{sec:laakso}

\subsection{A basis of the cycle space}

Let $s,t$ be the endpoints of $\mathcal{L}_0$, and orient its edge from $s$ to $t$. For
a directed edge $e=u\to v$ of $\mathcal{L}_k$, $k\in \mathbb{N}_0$, enumerate and orient
the edges in the cell replacing~$e$ as follows:
\begin{equation}
  \begin{array}{c|cccccc}
    i & 1 & 2 & 3 & 4 & 5 & 6\\ \hline
    e_i & u\to a & a\to r & r\to b & a\to l & l\to b & b\to v
  \end{array}.
  \label{tab:edges}
\end{equation}
This agrees with the orientation defined in Remark~\ref{rem:orientation}. The vertices
$a,r,l,b$ are new and are chosen separately for each edge $e$. We write
$E_k=E(\mathcal{L}_k)$ and $Z_k=Z(\mathcal{L}_k)$. The weighted edge space of
$\mathcal{L}_k$ is then $\ell_1(E_k)$. By induction, every edge of $\mathcal{L}_k$ lies
on a simple path from $s$ to $t$, and every such path has length $4^k$ and follows the
directions defined above.

To prove Theorem~\ref{thm:laakso}, we will use the construction of a basis of $Z_n$ from
\cite[Section~2.2]{DKO21}. We put
\begin{equation}\label{eq:cell-vectors}
  f=(1,\tfrac12,\tfrac12,\tfrac12,\tfrac12,1),
  \qquad h=(0,1,1,-1,-1,0).
\end{equation}
Let $k\in\N_0$ and define the propagation $S_k\colon\R^{E_k}\to\R^{E_{k+1}}$ as follows.
For $x\in\R^{E_k}$ and $e\in E_k$, let $e_1,\ldots,e_6$ be the edges of the cell
replacing $e$, in the order of \eqref{tab:edges}. Set $(S_kx)_{e_i}=x_e f_i$ for $1\le
i\le6$. In terms of transportation plans, this corresponds to a flow of $x_e$ through
each stem and $x_e/2$ through each of the two interior branches. Moreover, we write
$h_e$ for the vector with coefficients~$h$ on the six edges replacing $e$, in the order
of \eqref{tab:edges}, and zero elsewhere. This corresponds to the flow of one unit along
$a\to r\to b$ and back along $b\to l\to a$.

For completeness, we give a direct proof of the inductive step in the basis
construction.
\begin{lemma}\label{lem:laakso-cycle}
For every $k\in\N_0$,
\begin{equation*}
  Z_{k+1}=S_k(Z_k)\ \oplus\ \bigoplus_{e\in E_k}\R h_e.
\end{equation*}
\end{lemma}

\begin{proof}
Let $k\in\N_0$ and $z\in Z_{k+1}$. For each edge $e\in E_k$, $\partial z$ must be zero
at the four new vertices in the cell replacing $e$. This forces the six coefficients at
the new edges inserted instead of $e$ to have the form
\begin{equation*}
  (x_e,u_e,u_e,v_e,v_e,x_e),\qquad x_e=u_e+v_e,
\end{equation*}
where $u_e,v_e\in\R$ are the branch coefficients in the cell replacing $e$. Define
$\tilde z=(x_e)_{e\in E_k}\in\R^{E_k}$ by assigning the above common stem value $x_e$ of
each cell to the edge $e$ it replaces. At each old vertex (a vertex of $\mathcal{L}_k$),
the adjacent edges carry the same values $x_e$ as the corresponding stems in $z$, so
$\partial\tilde z=0$ and $\tilde z\in Z_k$.

Within each cell (on the six edges replacing $e$), we obtain a unique decomposition
\begin{equation*}
  (x_e,u_e,u_e,v_e,v_e,x_e)=x_ef+\frac{u_e-v_e}{2}h.
\end{equation*}
On the six edges replacing $e$, the vector $S_k\tilde z$ has coefficients $x_ef$, and
$h_e$ has coefficients $h$. Since the cells partition the edge set $E_{k+1}$, the
preceding equality in each cell gives
\begin{equation*}
  z=S_k\tilde z+\sum_{e\in E_k}\frac{u_e-v_e}{2}\,h_e \in S_k(Z_k)\ +\ \bigoplus_{e\in E_k}\R h_e.
\end{equation*}

Conversely, take $z\in Z_k$. At an old vertex $w$, each edge $e$ entering $w$ in
$\mathcal{L}_k$ is replaced there by a stem in $\mathcal{L}_{k+1}$ entering $w$ with
coefficient $z_e$. The same holds for edges leaving $w$. Hence $(\partial
S_kz)(w)=(\partial z)(w)=0$. In the cell replacing $e$, the incoming and outgoing sums
at $a$ and $b$ are both $z_e$, since $z_e/2+z_e/2=z_e$. At $r$ and $l$, the one incoming
edge and the one outgoing edge both have coefficient $z_e/2$. Thus $S_kz\in Z_{k+1}$.
Each $h_e$, $e\in E_k$, also belongs to $Z_{k+1}$. To see that the sum is direct,
suppose $S_ky+\sum_{e\in E_k}c_eh_e=0$ for $y\in Z_k$. On a stem of the cell replacing
$e$, this vector has coefficient $y_e$, so $y_e=0$ for every $e\in E_k$. Then on the
edge $a\to r$ of the cell replacing $e$, the coefficient is $c_e$, so every $c_e$ equals zero as
well.
\end{proof}

By repeatedly applying Lemma~\ref{lem:laakso-cycle}, we obtain a basis of $Z_n$ indexed
by $\bigsqcup_{k=0}^{n-1}E_k$, starting with the empty basis of $Z_0=\{0\}$. The vector
indexed by $e\in E_k$ is added to the basis of $Z_{k+1}$ as $h_e$, and then it is
propagated $n-k-1$ times by applying $S_{k+1},\ldots,S_{n-1}$. The resulting basis is
explicitly given by
\begin{equation}\label{eq:cyclebasis}
  \bigl(S_{n-1}\cdots S_{k+1}h_e\bigr)_{0\le k<n,\ e\in E_k},
\end{equation}
with the empty composition interpreted as the identity.

\subsection{Mapping the edge spaces into \texorpdfstring{$L_1$}{L1}}

Next, we define a map $U_k$ which maps $\ell_1(E_k)$ isometrically onto a subspace of
$L_1$ consisting of functions that are measurable with respect to a sigma-algebra
generated by a finite partition of $[0,1)$. The map sends the basis elements of $Z_k$
from \eqref{eq:cyclebasis} to scalar multiples of Haar functions.

To this end, we assign a dyadic interval $I_e$ to every edge $e\in E_k$,
$k=0,1,2,\ldots$. First, we assign $[0,1)$ to the edge of $\mathcal{L}_0$. For
$x\in\R^{E_k}$, we can think of an edge coefficient $x_e$, $e\in E_k$, as a signed mass
spread uniformly over the interval $I_e$. When constructing $\mathcal{L}_{k+1}$ from
$\mathcal{L}_k$, the edge $e$ is replaced by a cell consisting of six new edges as in
\eqref{tab:edges}. Thus, we split the interval $I=I_e$ into six parts. To keep the
density of a propagated flow constant across this cell, the \emph{stems} ($e_1,e_6$)
must occupy twice as much interval length as the interior edges ($e_2,e_3,e_4,e_5$). This
can be achieved by mapping the new edges $e_1,e_6$ to the left and right halves of
$I^-$, and the interior edges $e_2,e_3,e_4,e_5$ to the four quarters of $I^+$, which we
call $(I^+)_1,(I^+)_2,(I^+)_3,(I^+)_4$ (from left to right). The order is given by the
following table:
\begin{equation*}
  \begin{array}{c|cccccc}
    \text{edge}&e_2&e_3&e_4&e_5&e_1&e_6\\ \hline
    \text{interval}&(I^+)_1&(I^+)_2&(I^+)_3&(I^+)_4&(I^-)^+&(I^-)^-
  \end{array}
\end{equation*}
Thus, the interval assigned to $e_i$ has length $|I_e|f_i/4$ for $i=1,\ldots,6$, where
$f_i$ is the $i$th entry of $f$ in~\eqref{eq:cell-vectors}.

\begin{figure}[htbp]
  \centering
  \begin{tikzpicture}[x=.195cm,y=.92cm]
    \foreach \level in {0,1,2}{
      \draw[fill=black!8] (0,{-1.26*\level-.32})
        rectangle (64,{-1.26*\level+.32});
      \node[left=3pt] at (0,{-1.26*\level}) {$\mathcal P_{\level}$};
    }
    \node[above] at (0,.43) {$0$};
    \node[above] at (64,.43) {$1$};
    \foreach \boundary in {0,64}{
      \draw[dashed] (\boundary,.49)--(\boundary,.32)
        (\boundary,-.32)--(\boundary,-.94)
        (\boundary,-1.58)--(\boundary,-2.20)
        (\boundary,-2.84)--(\boundary,-2.97);
    }
    \foreach \start/\width in {0/8,8/8,16/8,24/8,32/16,48/16}{
      \foreach \pos/\weight in {1/.36,2/.36,3/.36,4/.85,6/.36}{
        \draw[line width=\weight pt] ({\start+\width*\pos/8},-2.84)
          --({\start+\width*\pos/8},-2.20);
      }
    }
    \foreach \boundary/\weight in {8/.45,16/.45,24/.45,32/1.05,48/.45}{
      \draw[line width=\weight pt] (\boundary,-.94)--(\boundary,-1.58);
      \draw[dashed,line width=\weight pt] (\boundary,-1.58)--(\boundary,-2.20);
    }
    \foreach \boundary/\weight in {8/.75,16/.75,24/.75,32/1.05,48/.75}
      \draw[line width=\weight pt] (\boundary,-2.20)--(\boundary,-2.84);
    \node at (32,0) {$I_e$};
    \foreach \midpoint/\child in {4/2,12/3,20/4,28/5,40/1,56/6}
      \node at (\midpoint,-1.26) {$I_{e_{\child}}$};
  \end{tikzpicture}
  \caption{The partitions $\mathcal P_0,\mathcal P_1,\mathcal P_2$.}
  \label{fig:partitions}
\end{figure}
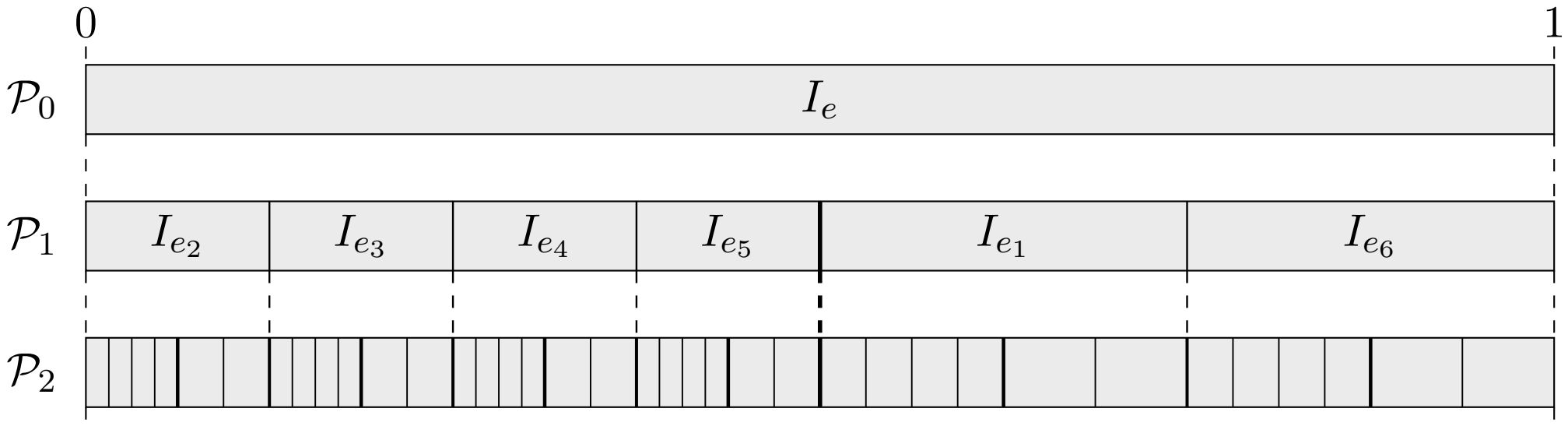

Now, for every $k\in\N_0$, let $\mathcal P_k=\{I_e:e\in E_k\}$. Then it follows by
induction that $\mathcal P_k$ is a partition of $[0,1)$. See Figure~\ref{fig:partitions}
for an illustration. Write $\mathcal{F}_k=\sigma(\mathcal P_k)$ for the sigma-algebra
generated by $\mathcal P_k$. The space $L_1(\mathcal{F}_k)$ consists of functions
constant on each interval of this partition. For $x\in\ell_1(E_k)$, we define
\begin{equation*}
  U_kx=\sum_{e\in E_k}\frac{x_e}{|I_e|}\one_{I_e}.
\end{equation*}
Then $U_k$ maps $\ell_1(E_k)$ isometrically onto $L_1(\mathcal{F}_k)$, since the
integral of $|U_kx|$ over $I_e$ is $|x_e|$ for every edge $e\in E_k$.

Note that in the step $k\to k+1$, we first split every interval $I_e$ into its two
halves to separate the \emph{interior} from the \emph{stems}, and then split $I_e^+$ to
separate the two interior branches
\begin{equation*}
  a\to r\to b,
  \qquad
  a\to l\to b.
\end{equation*}
If $x\in \mathbb{R}^{E_{k+1}}$ takes opposite values on these two branches (and vanishes
everywhere else), then $U_{k+1}x$ is a scalar multiple of a Haar function on the
interval $I_e^+$. The next lemma states that $U_n$ maps the cycle space $Z_n$ precisely
to the span of these Haar functions.

\begin{lemma}\label{lem:haar}
For every $n\in\N_0$,
\begin{equation}\label{eq:cycleimage}
  U_n(Z_n)=Y_n,\qquad \text{where }\quad
  Y_n=\operatorname{span}\{h_{I_e^+}:e\in E_k,\ 0\le k<n\}.
\end{equation}
\end{lemma}

\begin{proof}
For $n=0$, both $Z_0$ and $Y_0$ are zero. Thus, we fix $n\ge1$ and
$k\in\{0,\ldots,n-1\}$. Recall that the basis of $Z_n$ in \eqref{eq:cyclebasis} is
obtained by propagating the vectors $h_e$ from the earlier graphs.

For $e\in E_k$, write $e_1,\ldots,e_6$ for the six edges in $\mathcal{L}_{k+1}$ that
replace $e$, in the order of \eqref{tab:edges}. By construction, $|I_{e_i}|=f_i|I_e|/4$,
and $(S_kx)_{e_i}=f_ix_e$ for $x\in\R^{E_k}$. Thus, on the interval $I_{e_i}$, we have
\begin{equation*}
  U_{k+1}(S_kx)=\frac{f_ix_e}{|I_{e_i}|}
                =\frac{4x_e}{|I_e|}=4U_kx.
\end{equation*}
Hence $U_{k+1}S_kx=4U_kx$. Applying $U_{k+1}$ to $h_e$ gives
\begin{equation*}
  U_{k+1}h_e=\frac{8}{|I_e|}
  \bigl(\one_{I_{e_2}}+\one_{I_{e_3}}-\one_{I_{e_4}}-\one_{I_{e_5}}\bigr)
  =\frac{8}{|I_e|}h_{I_e^+}.
\end{equation*}
Each of the $n-k-1$ propagation steps contributes a factor $4$. Thus,
\begin{equation*}
  U_n(S_{n-1}\cdots S_{k+1}h_e)
  =4^{n-k-1}\frac{8}{|I_e|}h_{I_e^+}.
\end{equation*}
Since these vectors span $U_n(Z_n)$ by Lemma~\ref{lem:laakso-cycle}, we obtain
\eqref{eq:cycleimage}.
\end{proof}

\subsection{The cotype bound}

For $\mathcal A\subseteq\mathcal D_N$ and $Y=\operatorname{span}\{h_I:I\in\mathcal A\}$,
the estimate \eqref{eq:haar} reads
\begin{equation}\label{eq:finite-cotype}
  \biggl(\sum_{j=1}^{m}\|x_j+Y\|_{L_1^N/Y}^2\biggr)^{1/2}
  \le C_{\rm H}\,\E_\varepsilon
     \biggl\|\sum_{j=1}^{m}\varepsilon_jx_j+Y\biggr\|_{L_1^N/Y}
  \quad (m\in\N,\ x_1,\ldots,x_m\in L_1^N).
\end{equation}

We will apply this result to the collection $\{I_e^+:e\in E_k,\ 0\le k<n\}$ from
Lemma~\ref{lem:haar}.

\begin{proof}[Proof of Theorem~\ref{thm:laakso}]
In every step of the construction of the partitions $\mathcal P_k$, dyadic intervals~$I$
from the preceding partition $\mathcal P_{k-1}$ are split into smaller intervals of
length at least $|I|/8$. Therefore, each interval in $\mathcal P_n$ is a union of dyadic
intervals of length $2^{-(3n+1)}$, so $L_1(\mathcal{F}_n)\subset L_1^{3n}$. For $e\in
E_k$ with $k<n$, we have $|I_e^+|\ge 2^{-3k-1}>2^{-3n}$, so $I_e^+\in\mathcal D_{3n}$.

By \eqref{eq:tc} and Lemma~\ref{lem:haar}, $U_n\colon\ell_1(E_n)\to L_1(\mathcal{F}_n)$
induces an isometry of $\TC(\mathcal{L}_n)$ onto $L_1(\mathcal{F}_n)/Y_n$. Moreover, the
map
\begin{equation*}
  L_1(\mathcal{F}_n)/Y_n\longrightarrow L_1^{3n}/Y_n,
  \qquad g+Y_n\longmapsto g+Y_n,
\end{equation*}
is also an isometry, by the definition of the quotient norm. By \eqref{eq:finite-cotype}
with $N=3n$ and $Y=Y_n$, the space $L_1^{3n}/Y_n$ has cotype-$2$ constant at most
$C_{\rm H}$. Restricting the inequality to $L_1(\mathcal{F}_n)/Y_n$ proves the result.
\end{proof}

The above construction also yields monotone Schauder bases for $\TC(\mathcal{L}_n)$,
$n\in\N_0$.

\begin{corollary}\label{cor:laakso-monotone}
For each $n\in\N_0$, $\TC(\mathcal{L}_n)$ has a monotone basis.
\end{corollary}

\begin{proof}
By the proof of Theorem~\ref{thm:laakso}, $\TC(\mathcal{L}_n)$ is isometrically
isomorphic to $L_1(\mathcal{F}_n)/Y_n$, so we work in this space. Recall that the
partitions $\mathcal P_n$ are defined inductively: We start with $\mathcal
P_0=\{[0,1)\}$, and after constructing $\mathcal P_k$ for some $k\in\N_0$, we take each
dyadic interval $I$ in $\mathcal P_k$, split it into its two halves $I^+,I^-$, and then
perform three more splits to obtain the quarters of $I^+$, and one more split to obtain
the halves of $I^-$. Let $I_1,\ldots,I_M$ be the dyadic intervals that are split in
constructing $\mathcal P_n$ from $\{[0,1)\}$ by these successive bisections. Order them
so that each interval is split after all its ancestors. For $j=0,\ldots,M$, let
$\mathcal Q_j$ be the partition after the first $j$ splits, with $\mathcal
Q_0=\{[0,1)\}$ and $\mathcal Q_M=\mathcal P_n$.

For $j=1,\ldots,M$, consider the space of step functions that are constant on each
interval of the partition $\mathcal Q_{j-1}$. Splitting $I_j$ adds exactly one
dimension, spanned by $h_{I_j}$. Thus,
\begin{equation*}
  \one_{[0,1)}, h_{I_1},\ldots,h_{I_M}
\end{equation*}
is a basis of $L_1(\mathcal{F}_n)$. The basis projection $P_j$ onto the constant
function and the first $j$ Haar functions above is the conditional expectation with
respect to the sigma-algebra generated by $\mathcal Q_j$: it fixes $\ind_{[0,1)}, h_{I_1}, \ldots, h_{I_j}$ and averages each later Haar function to zero. Thus, it has norm one in $L_1$.
Moreover, each of the Haar functions $h_{I_e^+}$ spanning $Y_n$ is either preserved by
$P_j$ or mapped to zero, so $P_j(Y_n)\subset Y_n$. Thus, in $L_1(\mathcal{F}_n)/Y_n$,
the map $g+Y_n\mapsto P_jg+Y_n$ is well-defined, and
\begin{equation*}
  \|P_jg+Y_n\|
  \le\inf_{y\in Y_n}\|P_j(g-y)\|_1
  \le\inf_{y\in Y_n}\|g-y\|_1=\|g+Y_n\|.
\end{equation*}
Hence, the vectors
\begin{equation*}
  \one_{[0,1)}+Y_n
  \quad\text{and}\quad
  h_{I_j}+Y_n,\qquad
  1\le j\le M,\quad I_j\notin\{I_e^+:e\in E_k,\ 0\le k<n\},
\end{equation*}
in the same order as above, form a monotone basis of $L_1(\mathcal{F}_n)/Y_n$.
\end{proof}

\begin{figure}[!htbp]
  \centering
  \begin{tikzpicture}[
    x=1cm,y=.83cm,
    weight/.style={circle,draw,minimum size=5.4mm,inner sep=0pt,font=\footnotesize},
    every label/.append style={font=\small,label distance=.4pt}
  ]
    \foreach \shift/\bname/\ws/\wa/\wl/\wr/\wb/\wt in {
      0/4\one_I/-1/0/0/0/0/+1,
      2.95/4h_I/+1/-2/0/0/+2/-1,
      5.90/4h_{I^-}/-1/+1/0/0/+1/-1,
      8.85/8h_{(I^+)^+}/0/-1/0/+2/-1/0,
      11.80/8h_{(I^+)^-}/0/-1/+2/0/-1/0
    }{
      \begin{scope}[shift={(\shift,0)}]
      \node at (0,4.78) {$\bname$};
      \node[weight,label=right:$s$] (s) at (0,0) {$\ws$};
      \node[weight,label=right:$a$] (a) at (0,1) {$\wa$};
      \node[weight,label=left:$l$] (l) at (-.61,2) {$\wl$};
      \node[weight,label=right:$r$] (r) at (.61,2) {$\wr$};
      \node[weight,label=right:$b$] (b) at (0,3) {$\wb$};
      \node[weight,label=right:$t$] (t) at (0,4) {$\wt$};
      \draw (s)--(a)--(l)--(b)--(r)--(a) (b)--(t);
      \end{scope}
    }
  \end{tikzpicture}
  \caption{Vertex weights of the five basis vectors of $\TC(\mathcal{L}_1)$.}
  \label{fig:basis}
\end{figure}
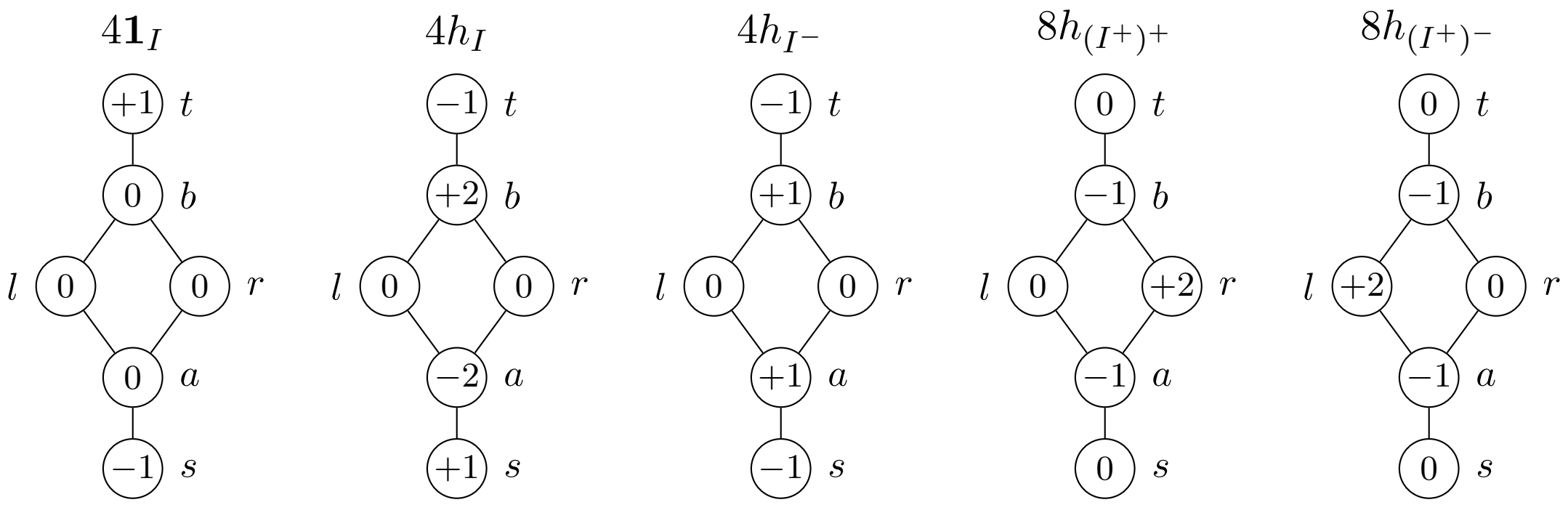

For $\TC(\mathcal{L}_1)$, Table~\ref{tab:basis} gives the basis vectors as vertex
measures, using the rescalings in the first column, with $I=[0,1)$.
Figure~\ref{fig:basis} shows their weights at the vertices of~$\mathcal{L}_1$.

\begin{table}[htbp]
  \centering
  \renewcommand{\arraystretch}{1.3}
    \begin{tabular}{c|c|l}
      Representative $g$ & Edge coefficients $U_1^{-1}g$
        & Vertex measure $\partial(U_1^{-1}g)$ \\ \hline
      $4\one_I$
        & $(1,\tfrac12,\tfrac12,\tfrac12,\tfrac12,1)$
        & $\delta_t-\delta_s$ \\
      $4h_I$
        & $(-1,\tfrac12,\tfrac12,\tfrac12,\tfrac12,-1)$
        & $\delta_s-2\delta_a+2\delta_b-\delta_t$ \\
      $4h_{I^-}$
        & $(1,0,0,0,0,-1)$
        & $\delta_a+\delta_b-\delta_s-\delta_t$ \\
      $8h_{(I^+)^+}$
        & $(0,1,-1,0,0,0)$
        & $2\delta_r-\delta_a-\delta_b$ \\
      $8h_{(I^+)^-}$
        & $(0,0,0,1,-1,0)$
        & $2\delta_l-\delta_a-\delta_b$
    \end{tabular}\par
  \vspace{8pt}
  \caption{A monotone basis of $\TC(\mathcal{L}_1)$.}
  \label{tab:basis}
\end{table}

\FloatBarrier

\section{The proof for graphs satisfying the equal-path condition}

\subsection{Decomposition of the graph}\label{sec:decomposition}
In the following, we will describe an explicit construction which yields all graphs
satisfying the equal-path condition (Definition~\ref{def:path}). We start with a graph
consisting of a single edge with ordered endpoints $(s,t)$ (its initial and final
vertices). Given two graphs $G_1$ and $G_2$ with disjoint vertex sets and ordered pairs
of endpoints $(s_1,t_1)$ and $(s_2,t_2)$, we can combine them using the following
operations.
\begin{itemize}
  \item In a \emph{series} composition, we construct a graph $G$ by taking the unions of
    the vertex and edge sets of $G_1$ and $G_2$ and identifying $t_1$ with $s_2$. The
    two new endpoints are $(s_1,t_2)$.
  \item In a \emph{parallel} composition, we construct a graph $G$ by taking the unions
    of the vertex and edge sets of $G_1$ and $G_2$ and identifying $s_1$ with $s_2$ and
    $t_1$ with $t_2$, making no other identifications. For parallel compositions, we
    require that the endpoint distances are equal, i.e.,
    $d_{G_1}(s_1,t_1)=d_{G_2}(s_2,t_2)$. The new endpoints are $s_1$ (identified
    with~$s_2$) and $t_1$ (identified with~$t_2$).
\end{itemize}
We can also combine several graphs $G_1,\ldots,G_m$ in parallel (assuming they have
pairwise disjoint vertex sets and equal endpoint distances) by starting with $G_1$ and
successively joining each of $G_2,\ldots,G_m$ in parallel.

For $S\subseteq V(G)$, let $G\setminus S$ denote the subgraph obtained by deleting the
vertices in $S$ and all edges incident to them. The interior vertex set of a simple path
$v_0,e_1,v_1,\dots,e_r,v_r$ with $r\ge 1$ is $\{v_i:1\le i<r\}$.

The proof of our next result (\Cref{lem:structure}) uses Menger's
theorem~\cite{zbMATH02582908} (see also \cite[Corollary~3.3.5(i)]{MR3644391}).

\begin{theorem}[Menger]
Let $G$ be a finite simple graph and let $s,t\in V(G)$ be distinct nonadjacent vertices.
The maximum number of simple $s$--$t$ paths in $G$ with pairwise disjoint interior
vertex sets equals the minimum size of a set $S\subseteq V(G)\setminus\{s,t\}$ whose
deletion separates $s$ and $t$.
\end{theorem}

\begin{lemma}\label[lemma]{lem:structure}
Let $G$ be a graph with two distinguished vertices $s\ne t$. The following conditions
are equivalent.
\begin{enumerate}
  \item[(a)] $G$ satisfies the equal-path condition (Definition~\ref{def:path}).
  \item[(b)] $G$ can be constructed from single-edge graphs with ordered endpoints by
    finitely many series and parallel compositions as defined above, with $(s,t)$ as the
    final endpoints. At each parallel composition, the endpoint distances of the two
    graphs must be equal.
\end{enumerate}
\end{lemma}
\begin{proof}
\noindent\textit{(b) $\Longrightarrow$ (a).}
In a series composition of two graphs $G_1$ and $G_2$, a simple path between the new
endpoints traverses a simple path in $G_1$, followed by a simple path in $G_2$, and the
lengths add. In a parallel composition, it traverses either $G_1$ or $G_2$, and the
lengths are equal. Every edge still lies on a simple path between the new
endpoints.\medskip

\noindent\textit{(a) $\Longrightarrow$ (b).}
We induct on the number of edges of $G$. If $G$ consists of a single edge, the assertion
is true. Any direct edge from $s$ to $t$ can be split off as a parallel branch, so
henceforth we assume that there is no such direct edge. We distinguish three cases.

\textit{Case 1. Some vertex $v\in V(G)\setminus\{s,t\}$ separates $s$ and $t$.}
Let $G_s$ and $G_t$ be the components of $G\setminus\{v\}$ containing $s$ and $t$,
respectively. If there were a third component $H$, connectedness of $G$ would give a
path from a vertex of $H$ to $s$. The first edge on this path leaving $H$ must end at
$v$, since otherwise it would connect two components of $G\setminus\{v\}$. By
assumption, this edge belongs to a simple path from $s$ to $t$. But such a path would
have to enter and leave $H$ through $v$, since $s$ and $t$ lie outside $H$. Such a path
would repeat $v$, a contradiction. Now, to $G_s$ and $G_t$, we add separate copies
$v_1,v_2$ of $v$, along with copies of all edges $e\in E(G)$ leading from $v$ into $G_s$
(resp.\ $G_t$). The resulting graphs have ordered endpoints $(s,v_1)$ and $(v_2,t)$, and
identifying $v_1$ with $v_2$ joins them in series. They both satisfy the equal-path
condition: Every edge in the first graph lies on a simple $s$--$t$ path and hence on a
simple $s$--$v_1$ path. Moreover, every simple path from $s$ to $v_1$ can be extended by
a fixed simple path from $v_2$ to $t$, so they all have the same length. Analogous
statements hold in the second graph.

\textit{Case 2. $G\setminus\{s,t\}$ is disconnected.}
Let $G_1,\ldots,G_m$, with $m\ge2$, be the components of $G\setminus\{s,t\}$. For each
$i$, let $\widehat G_i$ consist of $G_i$ together with separate copies of $s$ and $t$
(which we may identify with the original $s$ and $t$), and copies of all edges from $s$
or $t$ into $G_i$. Every simple path in $G$ from $s$ to $t$ has at least one vertex
other than $s$ and $t$, since we excluded direct edges. These interior vertices form a
path in $G\setminus\{s,t\}$, so they all lie in one component $G_i$. By the hypothesis,
every edge $e$ of $\widehat G_i$ is contained in a simple path from $s$ to $t$ (in $G$).
This path lies in $\widehat G_i$ because $e$ has an endpoint in $G_i$. Moreover, every
simple path between the endpoints of $\widehat G_i$ has length $L=d_G(s,t)$, so
$\widehat G_i$ satisfies Definition~\ref{def:path}. Thus $G$ is obtained by a sequence
of parallel compositions, starting with $\widehat G_1$ and adding $\widehat
G_2,\ldots,\widehat G_m$ one at a time.

\textit{Case 3. No vertex in $V(G)\setminus\{s,t\}$ separates $s$ and $t$, and
$G\setminus\{s,t\}$ is connected.}
We show that this case is impossible. To apply Menger's theorem, keep only one edge from
each set of parallel edges of $G$; this yields a simple graph. Note that $s$ and $t$ are
nonadjacent, and by deleting at most one vertex of $V(G)\setminus \{ s,t \}$, we cannot
separate them. Hence, Menger's theorem gives two simple $s$--$t$ paths $P,Q$ with
disjoint interior vertex sets in the aforementioned simple graph (and thus, in~$G$).
Both have interior vertices. In $G\setminus\{s,t\}$, choose a path $R$ of minimum length
from an interior vertex $a$ of $P$ to an interior vertex $b$ of $Q$. The interior of $R$
meets neither $P$ nor $Q$ by the minimality of~$R$. Following $P$ from $s$ to $a$, then
$R$ from $a$ to $b$, then $Q$ from $b$ to $t$ gives a simple path from $s$ to~$t$.
Following $Q$ from $s$ to $b$, then $R$ from $b$ to $a$, then $P$ from $a$ to $t$ gives
another one. By Remark~\ref{rem:orientation}, both paths must follow the orientation of
increasing distance from~$s$. But they traverse $R$ in opposite directions, a
contradiction.
\end{proof}

\subsection{A basis of the cycle space}\label{sec:general-cycles}
From now on, we fix a graph $G$ and one construction of $G$ by series and parallel
compositions as in Lemma~\ref{lem:structure}. We define a rooted binary tree
$\mathcal{T}_G$ recording the construction steps: Its root represents the entire graph
$G$. If the graph represented by a node $v\in \mathcal{T}_G$ is constructed as a
composition, then $v$ has two children, one for each of the two graphs being combined.
We call $v$ a \emph{series} or \emph{parallel} node, depending on the operation. Each
leaf $v$ of $\mathcal{T}_G$ represents a single edge $e_v$ of $G$. For each node $v\in
\mathcal{T}_G$, write $G_v$ for the corresponding graph, $(s_v,t_v)$ for its ordered
endpoints, and $L_v=d_{G_v}(s_v,t_v)$ for the distance between these endpoints. We
orient the edges of $G$ as in Remark~\ref{rem:orientation}. This orientation agrees with
the order of the endpoints of each single-edge graph (i.e., leaf of~$\mathcal{T}_G$)
because the orientation is preserved throughout the construction.

Our next goal is to construct a basis for the cycle space $Z(G)$. For each node $v\in
\mathcal{T}_G$, we define a vector $f_v\in\mathbb R^{E(G_v)}$ recursively. If $v$ is a
leaf, assign the coefficient $1$ to its only edge. If $v$ has children $u,w$, let
$(f_u,f_w)$ denote the vector that assigns $f_u(e)$ to each edge $e$ of $G_u$ and
$f_w(e)$ to each edge $e$ of $G_w$. Set
\begin{equation}\label{eq:fv-recursion}
  f_v=(f_u,f_w)\quad\text{if $v$ is a series node},\qquad
  f_v=\tfrac12(f_u,f_w)\quad\text{if $v$ is a parallel node}.
\end{equation}
We prove by induction on the tree $\mathcal T_G$ that the divergence of $f_v$ on $G_v$
is $\delta_{t_v}-\delta_{s_v}$. If $v$ is a leaf, this is clear. Otherwise, let $u,w$ be
the children of $v$. We can view the divergences of $f_u$ on $G_u$ and $f_w$ on $G_w$ as
measures on $G_v$. If $v$ is a series node and $j$ is the vertex joining its two
subgraphs, induction gives
\begin{equation*}
  \partial f_v=(\delta_j-\delta_{s_v})+
               (\delta_{t_v}-\delta_j)=\delta_{t_v}-\delta_{s_v}.
\end{equation*}
If $v$ is a parallel node, both subgraphs $G_u$ and $G_w$ have endpoints $(s_v,t_v)$. So
we get
\begin{equation*}
  \partial f_v=\tfrac12(\delta_{t_v}-\delta_{s_v})+
               \tfrac12(\delta_{t_v}-\delta_{s_v})
               =\delta_{t_v}-\delta_{s_v}.
\end{equation*}
Now, for each parallel node $v\in\mathcal T_G$ with children $u,w$, we define
$z_v\in\mathbb R^{E(G)}$ as the vector $(f_u,-f_w)$ extended by zero outside $E(G_v)$.

\begin{lemma}\label{lem:cycle}
Let $G$ satisfy the equal-path condition. Then the set $\{z_v : v\in\mathcal T_G\text{
is a parallel node}\}$, with $z_v$ and $\mathcal{T}_G$ defined as above, is a basis of
the cycle space~$Z(G)$.
\end{lemma}
\begin{proof}
For each node $v\in\mathcal T_G$, write $Z(G_v)$ for the cycle space of $G_v$, with the
edge orientations used above. Let $\mathcal T_G^v$ be the subtree of $\mathcal T_G$
rooted at $v$. We prove by induction that the set $\{z_a : a\in\mathcal T_G^v\text{ is a
parallel node}\}$ is a basis of $Z(G_v)$, where each $z_a$ is restricted to $E(G_v)$. If
$v$ is a leaf, then $G_v$ consists of one edge with distinct endpoints, so its cycle
space is zero.

Now let $v$ have children $u,w$ and let $x\in Z(G_v)$. Write $x=(x_u,x_w)$, where $x_u$
and $x_w$ are the restrictions of $x$ to the edge sets of $G_u$ and $G_w$, respectively.
We may regard $\partial x_u$ and $\partial x_w$ as measures on $G_v$ using the vertex
identifications.

\emph{Case 1. $v$ is a series node.}
Then the subgraphs $G_u$ and $G_w$ share exactly one joining vertex~$j$. Thus, for $b\in
V(G_u)\setminus\{j\}$ we have $(\partial x_u)(b)=(\partial x)(b)=0$, and for $b\in
V(G_w)\setminus\{j\}$ we have $(\partial x_w)(b)=(\partial x)(b)=0$. The divergence
$\partial x_u$ has total mass zero, since each edge contributes opposite coefficients at
its two endpoints. Thus,
\begin{equation*}
  0=\sum_{b\in V(G_u)}(\partial x_u)(b)=(\partial x_u)(j).
\end{equation*}
Analogously, $(\partial x_w)(j)=0$. Conversely, if $x_u\in\mathbb R^{E(G_u)}$ and
$x_w\in\mathbb R^{E(G_w)}$ have zero divergence, then $x=(x_u,x_w)\in\mathbb R^{E(G_v)}$
has zero divergence. Hence,
\begin{equation*}
  Z(G_v)=Z(G_u)\oplus Z(G_w).
\end{equation*}

\emph{Case 2. $v$ is a parallel node.}
The subgraphs $G_u$ and $G_w$ share exactly the endpoints $s_v,t_v$. For $b\in
V(G_u)\setminus\{s_v,t_v\}$ we have $(\partial x_u)(b)=(\partial x)(b)=0$, and for $b\in
V(G_w)\setminus\{s_v,t_v\}$ we have $(\partial x_w)(b)=(\partial x)(b)=0$. Since
$\partial x_u$ has total mass zero, this implies $\partial x_u = \alpha(\delta_{t_v} -
\delta_{s_v})$ for some $\alpha\in \mathbb{R}$. Since $\partial x_u+\partial
x_w=\partial x=0$ on $G_v$, we obtain $\partial x_w=-\alpha(\delta_{t_v}-\delta_{s_v})$.
We regard $z_v=(f_u,-f_w)$ as a vector in $\mathbb R^{E(G_v)}$. Recall that the
divergences of $f_u$ and $f_w$, viewed on $G_v$, are both $\delta_{t_v}-\delta_{s_v}$.
Thus, $z_v$ belongs to $Z(G_v)$, and
\begin{equation}\label{eq:1}
  x-\alpha z_v=(x_u-\alpha f_u,\ x_w+\alpha f_w)
  \in Z(G_u)\oplus Z(G_w).
\end{equation}
In any decomposition $x=(y_u,y_w)+\beta z_v$ with $y_u\in Z(G_u)$, $y_w\in Z(G_w)$, and
$\beta\in \mathbb{R}$, restricting to~$G_u$ gives $x_u=y_u+\beta f_u$. Applying
$\partial$ and evaluating at $t_v$ gives $\alpha=(\partial x_u)(t_v)=\beta$, and then
$y_u,y_w$ are the restrictions of $x-\alpha z_v$ in~\eqref{eq:1}. Thus,
\begin{equation*}
  Z(G_v)=Z(G_u)\oplus Z(G_w)\oplus\mathbb R z_v.
\end{equation*}

In each case, inserting the bases for $Z(G_u)$ and $Z(G_w)$ gives a basis for $Z(G_v)$.
At the root of~$\mathcal{T}_G$, we obtain the claimed basis of $Z(G)$.
\end{proof}

\subsection{Proof of the cotype bound}\label{sec:general-cotype}
Let $G$ be a graph satisfying the equal-path condition, and fix a construction tree
$\mathcal T_G$ as above. For each node $v$, let $L_v=d_{G_v}(s_v,t_v)$ be the shortest
path length from $s_v$ to $t_v$ in $G_v$. To prove that $\TC(G)$ has cotype~$2$, as in
the case of Laakso graphs, we embed the weighted edge space $\ell_1(E(G),\ell)$ into
$L_1$ by assigning a subset $A_e\subset [0,1)$ to each edge $e$ of $G$. We first assume
that at each series node $v\in\mathcal T_G$, the length $L_v$ is split in dyadic
proportions. Recall that for Laakso graphs, the sets $A_e$ can be chosen so that each
basis vector of $Z(G)$ maps to a multiple of a single Haar function. In the construction
below, a basis vector of $Z(G)$ may map to a multiple of a sum of Haar functions with
disjoint supports. By averaging over the sets $A_e$ and applying the cotype estimate for
Haar quotients \eqref{eq:haar}, we obtain the desired bound. We then extend the result
to arbitrary positive edge lengths by approximation.

\begin{assumption}\label{ass:dyadic}
For every series node $v\in \mathcal{T}_G$ and each of its children~$u$, the ratio
$L_u/L_v$ is a dyadic rational, i.e., a number of the form $k/2^r$ with $k$ an integer
and $r$ a nonnegative integer.
\end{assumption}

\begin{definition}\label{def:dyadic-families}
For each node $v\in \mathcal T_G$, we recursively define a family $\mathcal I_v$ of
dyadic intervals. For the root of $\mathcal{T}_G$, take the family $\{[0,1)\}$. If $v$
has children $u,w$, define $\mathcal I_u$ and $\mathcal I_w$ as follows.
\begin{itemize}
  \item If $v$ is a series node, let $u$ be the child corresponding to the first
    subgraph in the series composition, and write $L_u/L_v=k/2^r$ with $k,r\in
    \mathbb{N}_0$. Divide each $I\in \mathcal{I}_v$ into $2^r$ dyadic intervals of equal
    length. Put the first $k$ intervals, from left to right, into $\mathcal I_u$ and the
    remaining intervals into $\mathcal I_w$.
  \item If $v$ is a parallel node, for each $I\in\mathcal I_v$, put its left half $I^+$
    into $\mathcal I_u$ and its right half $I^-$ into $\mathcal I_w$.
\end{itemize}
For every $v\in \mathcal{T}_G$, we define $A_v=\bigcup_{I\in\mathcal I_v} I$. If $v$ is
a leaf representing an edge $e\in E(G)$, we also write $A_e = A_v$.
\end{definition}

The intervals $I$ in each family $\mathcal{I}_v$, $v\in \mathcal{T}_G$, are pairwise
disjoint. If $v$ has children $u,w$, then $A_u$ and $A_w$ partition $A_v$. Thus, the
sets $A_e$ associated with the leaves of $\mathcal{T}_G$ partition $[0,1)$. Let $N\in
\mathbb{N}$ be sufficiently large such that all intervals $I\in \mathcal{I}_v$, $v\in
\mathcal{T}_G$, belong to $\mathcal D_N$, and hence their indicator functions belong to
$L_1^N$.

Write $L=d_G(s,t)$ for the distance between the endpoints $s$ and $t$ of $G$. Let
$v_0,\ldots,v_m=v$ be the path in $\mathcal T_G$ from the root to $v$, and let $p_v$
count the parallel nodes among $v_0,\ldots,v_{m-1}$. For an edge $e$, write $p_e=p_v$
for the leaf $v$ representing $e$. Multiplying the length ratios at each step gives
\begin{equation}\label{eq:2}
  |A_v|=2^{-p_v}
  \prod_{\substack{0\le i<m\\ v_i\text{ is a series node}}}
  \frac{L_{v_{i+1}}}{L_{v_i}}
  =2^{-p_v}\prod_{i=0}^{m-1}\frac{L_{v_{i+1}}}{L_{v_i}}
  =2^{-p_v}\frac{L_v}{L}.
\end{equation}
The middle equality holds because at parallel nodes $v_i$, we have
$L_{v_{i+1}}=L_{v_i}$. If $v$ is the root of $\mathcal{T}_G$, the products
in~\eqref{eq:2} are empty and equal to $1$. For $x=(x_e)_{e\in
E(G)}\in\ell_1(E(G),\ell)$, define $Ux\in L_1^N$ by
\begin{equation}\label{eq:edge-isometry}
  Ux=\sum_{e\in E(G)}2^{p_e}Lx_e\ind_{A_e}.
\end{equation}
Recall that the sets $A_e$, $e\in E(G)$, partition $[0,1)$. If $v$ is the leaf
representing $e$, then $G_v$ consists of the single edge $e$, so
$L_v=d_{G_v}(s_v,t_v)=\ell_e$. Hence
\begin{equation*}
  \|Ux\|_{L_1}=\sum_{e\in E(G)}2^{p_e}L|x_e||A_e|
  =\sum_{e\in E(G)}\ell_e|x_e|=\|x\|_{1,\ell}.
\end{equation*}
The image of $U$ consists of the functions in $L_1^N$ that are constant on each $A_e$.
For a parallel node $v\in \mathcal{T}_G$ with children $u,w$, set
$g_v=\ind_{A_u}-\ind_{A_w}$. Recall that $z_v=(f_u,-f_w)$ on the edges of the two
children, and it is zero elsewhere. If $e\in E(G_u)$, the recursion in
\eqref{eq:fv-recursion} gives $(z_v)_e=2^{-(p_e-p_u)}$. Indeed, the coefficient $1$ at
the leaf representing $e$ is multiplied by $1/2$ at each parallel node on the path in
$\mathcal T_G$ from $u$ to that leaf, and by $1$ at each series node. If $e\in E(G_w)$,
the same calculation for $-f_w$ gives $(z_v)_e=-2^{-(p_e-p_w)}$. The function $Uz_v$ has
constant value $2^{p_e}L(z_v)_e$ on $A_e$. Since $p_u=p_w=p_v+1$, we obtain
\begin{equation}\label{eq:image}
  Uz_v=2^{p_v+1}L g_v,\qquad U(Z(G))=\operatorname{span}\{g_v:v\in \mathcal{T}_G\text{ is a parallel node}\}.
\end{equation}

Note that for a parallel node $v$ with children $u,w$, the left and right halves of each
$I\in\mathcal I_v$ lie in $A_u$ and $A_w$, respectively. Consequently, $g_v$ agrees with
$h_I$ on $I\in \mathcal{I}_v$ and vanishes outside $A_v$. Thus,
\begin{equation}\label{eq:parallel-haar}
  g_v=\ind_{A_u}-\ind_{A_w}
      =\sum_{I\in\mathcal I_v}h_I.
\end{equation}
In particular, by \eqref{eq:image}, the image $U(Z(G))$ is contained in the space
\begin{equation}\label{eq:haar-span}
  Y=\operatorname{span}\{h_I:I\in\mathcal I_v,\ v\in \mathcal{T}_G\text{ parallel}\}
  \subset L_1^N.
\end{equation}

Let $\mathcal F_G$ be the $\sigma$-algebra generated by the partition $\{A_e:e\in
E(G)\}$ of $[0,1)$. Let $\mathbb{E}_G\colon L_1^N\to L_1^N$ denote the conditional
expectation with respect to $\mathcal F_G$. Thus, $\mathbb{E}_G$ is a norm-one
projection onto $L_1(\mathcal F_G)$, which is the image of $U$.

\begin{lemma}\label{lem:conditional-haar}
Let $v$ be a parallel node of $\mathcal T_G$, and let $\mathcal I_v$ be its interval
family from Definition~\ref{def:dyadic-families}. Let $\mathbb{E}_G$ be the conditional
expectation defined above, and let $g_v$ be as in \eqref{eq:parallel-haar}. Then
\begin{equation*}
  \mathbb{E}_G h_I=\frac{|I|}{|A_v|}\,g_v\qquad (I\in \mathcal{I}_v).
\end{equation*}
\end{lemma}
\begin{proof}
Fix $I\in\mathcal I_v$ and an edge $e\in E(G_v)$. Let $v=v_0,\ldots,v_m$ be the unique
path in $\mathcal T_G$ from $v$ to the leaf representing $e$. We prove by induction that
\begin{equation}\label{eq:interval-intersection}
  |I\cap A_{v_j}|=\frac{|I|}{|A_v|}\,|A_{v_j}|
  \qquad (0\le j\le m).
\end{equation}
For $j=0$, this follows from $I\subseteq A_v$. For $j<m$, let
$\rho_j=L_{v_{j+1}}/L_{v_j}$ if $v_j$ is a series node and $\rho_j=1/2$ if $v_j$ is a
parallel node. By Definition~\ref{def:dyadic-families}, each $K\in\mathcal I_{v_j}$
satisfies $|K\cap A_{v_{j+1}}|=\rho_j|K|$. Hence $|A_{v_{j+1}}|=\rho_j|A_{v_j}|$.
Observe that each $K\in\mathcal I_{v_j}$ is contained in an interval of $\mathcal I_v$,
so it is either contained in $I$ or disjoint from $I$. The intervals $K\in\mathcal
I_{v_j}$ with $K\subseteq I$ partition $I\cap A_{v_j}$. Intersecting these intervals
with $A_{v_{j+1}}$, summing the resulting lengths, and using
\eqref{eq:interval-intersection} for $j$, we get
\begin{equation*}
  |I\cap A_{v_{j+1}}|
  =\sum_{\substack{K\in\mathcal I_{v_j}\\K\subseteq I}}\rho_j|K|
  =\rho_j|I\cap A_{v_j}|
  =\frac{|I|}{|A_v|}\,|A_{v_{j+1}}|,
\end{equation*}
as claimed. In particular, $|I\cap A_e|/|A_e|=|I|/|A_v|$.

Let $u,w$ be the children of $v$, with the left half $I^+$ assigned to $u$ and $I^-$ to
$w$ as in Definition~\ref{def:dyadic-families}. On $I\cap A_e$, the Haar function $h_I$
equals $+1$ if $e\in E(G_u)$ and $-1$ if $e\in E(G_w)$. It vanishes on $A_e\setminus I$.
For any $e'\in E(G)\setminus E(G_v)$, the set $A_{e'}$ is disjoint from $I$, so $h_I$
vanishes on $A_{e'}$. For $e\in E(G_v)$, the average of $h_I$ on $A_e$ is the constant
value of $g_v$ on $A_e$ multiplied by $|I\cap A_e|/|A_e|=|I|/|A_v|$. On every other
$A_{e'}$, both the average and $g_v$ are zero. Hence $\mathbb{E}_G h_I=(|I|/|A_v|)g_v$.
\end{proof}

\begin{proof}[Proof of Theorem~\ref{thm:main}]
First, suppose that Assumption~\ref{ass:dyadic} holds. Let $Y$ be the space defined in
\eqref{eq:haar-span}. By \eqref{eq:image} and Lemma~\ref{lem:conditional-haar},
$\mathbb{E}_G(Y)\subseteq U(Z(G))$. For $x\in\ell_1(E(G),\ell)$ and $h\in Y$, the
isometry~\eqref{eq:tc} gives
\begin{equation*}
  \|\partial x\|_{\TC(G)}=\dist(Ux,U(Z(G)))\le\|Ux-\mathbb{E}_G h\|_1
  =\|\mathbb{E}_G(Ux-h)\|_1\le\|Ux-h\|_1.
\end{equation*}
Taking the infimum over $h$, and using $U(Z(G))\subset Y$ for the opposite inequality,
gives $\|\partial x\|_{\TC(G)} = \|Ux + Y\|_{L_1^N/Y}$. Thus, $\TC(G)$ embeds
isometrically in $L_1^N/Y$. By \eqref{eq:haar}, this gives $C_2(\TC(G))\le C_{\rm H}$.

\emph{Proof for arbitrary edge lengths.}
We construct auxiliary graphs $G^{(j)}$, $j\in \mathbb{N}$, with the same vertices and
edges as $G$ and with new edge lengths $\ell_e^{(j)}$. Keep $\mathcal T_G$ and
$L=d_G(s,t)$ fixed. For each $j$, define the new lengths $L_v^{(j)}$ recursively,
starting with length $L$ at the root of $\mathcal{T}_G$. At a series node $v\in
\mathcal{T}_G$ with first child $u$ and second child $w$, choose dyadic rationals
$r_v^{(j)}\in(0,1)$ converging to $L_u/L_v$ as $j\to\infty$, and set
$L_u^{(j)}=r_v^{(j)}L_v^{(j)}$ and $L_w^{(j)}=(1-r_v^{(j)})L_v^{(j)}$. At a parallel
node $v$ with children $u,w$, set $L_u^{(j)}=L_w^{(j)}=L_v^{(j)}$. Since the ratios
$r_v^{(j)}$ and $1-r_v^{(j)}$ are dyadic rationals, each auxiliary graph $G^{(j)}$
satisfies Assumption~\ref{ass:dyadic}, so the preceding cotype bound applies to its
transportation cost space. The resulting leaf lengths $\ell_e^{(j)}$ converge to
$\ell_e$ because each is the product of $L$ and finitely many convergent factors. Set
\begin{equation*}
  a_j=\min_{e\in E(G)}\ell_e^{(j)}/\ell_e,\qquad
  b_j=\max_{e\in E(G)}\ell_e^{(j)}/\ell_e.
\end{equation*}
Since the edge set is finite, $a_j,b_j\to1$. Use the same edge orientations for $G$ and
all $G^{(j)}$. The map $\partial$ depends only on the ordered endpoints of each edge, so
every choice of lengths gives a norm on the same underlying vector space $Q=\mathbb
R^{E(G)}/\ker\partial$. For $\xi\in Q$ and $j\in \mathbb{N}$, write
\begin{equation*}
  \|\xi\|=\inf_{x\in\xi}\sum_e\ell_e|x_e|,
  \qquad
  \|\xi\|_j=\inf_{x\in\xi}\sum_e\ell_e^{(j)}|x_e|.
\end{equation*}
By the definitions of $a_j$ and $b_j$, we have $a_j\ell_e\le\ell_e^{(j)}\le b_j\ell_e$
for every $e\in E(G)$, so
\begin{equation}\label{eq:quotient-norm-comparison}
  a_j\|\xi\|\le\|\xi\|_j\le b_j\|\xi\|\qquad(\xi\in Q).
\end{equation}
Now fix any $\xi_1,\ldots,\xi_m\in Q$. Applying the dyadic result to $(Q,\|\cdot\|_j)$,
which is isometric to $\TC(G^{(j)})$, and using \eqref{eq:quotient-norm-comparison}
gives
\begin{equation*}
  \biggl(\sum_{i=1}^m\|\xi_i\|^2\biggr)^{1/2}
  \le \frac{1}{a_j}\biggl(\sum_{i=1}^m\|\xi_i\|_j^2\biggr)^{1/2}
  \le \frac{C_{\rm H}}{a_j}\E\biggl\|\sum_{i=1}^m\varepsilon_i\xi_i\biggr\|_j
  \le \frac{b_j}{a_j}C_{\rm H}\E\biggl\|\sum_{i=1}^m\varepsilon_i\xi_i\biggr\|.
\end{equation*}
As $j\to\infty$, the factor $b_j/a_j$ tends to $1$. Hence, the space $(Q,\|\cdot\|)$,
which is isometric to $\TC(G)$, has cotype~$2$ with constant at most $C_{\rm H}$.
\end{proof}

\subsection{A monotone basis of the transportation cost space}
\label{sec:general-monotone}
We can also extend the argument of Corollary~\ref{cor:laakso-monotone} to this more general setting. This yields the following result.

\begin{corollary}\label{cor:general-monotone}
If a graph $G$ satisfies the equal-path condition of Definition~\ref{def:path}
for some distinguished vertices $s$ and $t$, then $\TC(G)$ has a monotone basis.
\end{corollary}

\begin{proof}
Fix a construction tree $\mathcal T_G$, as before. If the length ratios at all series
nodes are dyadic rationals, we use the sets $A_v=\bigcup_{I\in\mathcal I_v}I$, $v\in \mathcal{T}_G$, from
Definition~\ref{def:dyadic-families}. If some series ratio is not dyadic, we define the sets $A_v$ recursively as follows, starting
with $A_r=[0,1)$ at the root $r$ of $\mathcal{T}_G$. For each node $v$ with
children $u,w$, split $A_v$ into two half-open subintervals $A_u,A_w$.
At a series node~$v$, with $G_u$ the first subgraph in the composition, their relative lengths are
$L_u/L_v$ and $L_w/L_v$, respectively. At a parallel node, they have equal length.
For either construction, \eqref{eq:2} gives $2^{p_e}L|A_e|=\ell_e$ for every edge $e$ of $G$.
Hence, the formula for $U$ in \eqref{eq:edge-isometry} defines
an isometry from $\ell_1(E(G),\ell)$ onto $L_1(\mathcal F_G)$.
Thus,~\eqref{eq:tc} identifies $\TC(G)$ isometrically with
$L_1(\mathcal F_G)/U(Z(G))$.

At a parallel node $v\in \mathcal{T}_G$ with children $u,w$, put $g_v=\ind_{A_u}-\ind_{A_w}$.
For either construction,
the computation in~\eqref{eq:image} gives $Uz_v=2^{p_v+1}L g_v$, where $z_v$ equals $(f_u,-f_w)$ on $E(G_v)$ and zero
on the remaining edges of $G$, as before.
At a series node $v$, put
\begin{equation}\label{eq:series-node-contrast}
  g_v=\frac{L_w}{L_v}\ind_{A_u}-\frac{L_u}{L_v}\ind_{A_w}.
\end{equation}
In both cases, $g_v$ takes distinct values on the two children and has integral
zero on $A_v$. Enumerate the series and parallel
nodes of $\mathcal T_G$ as $v_1,\ldots,v_m$ so that if $v_i$ is the parent of
$v_j$, then $i<j$. Start with $\mathcal Q_0=\{[0,1)\}$. For $j=1,\ldots,m$,
let $u,w$ be the children of $v_j$ and form a partition $\mathcal Q_j$ of $[0,1)$ by replacing
$A_{v_j}\in \mathcal Q_{j-1}$ by $A_u$ and $A_w$.
In the space of step functions constant on each set of $\mathcal Q_{j-1}$,
splitting $A_{v_j}$ adds exactly one dimension,
spanned by $g_{v_j}$. The final partition consists of the
sets $A_e$, $e\in E(G)$, so $\ind_{[0,1)},g_{v_1},\ldots,g_{v_m}$ is a basis of
$L_1(\mathcal F_G)$.

By \eqref{eq:image}, the functions $g_{v_i}$ indexed by parallel nodes span
$U(Z(G))$. Hence, the cosets of $\ind_{[0,1)}$ and of the functions
$g_{v_i}$ indexed by series nodes, in increasing order of $i$, form a basis of
$L_1(\mathcal F_G)/U(Z(G))$. To see that it is monotone, take the conditional expectation
with respect to $\sigma(\mathcal Q_j)$ for $0\le j\le m$. It fixes the constant function
and every $g_{v_i}$ with $i\le j$. For $i>j$, the set $A_{v_i}$ lies in one
atom of $\mathcal Q_j$ and $g_{v_i}$ has integral zero there and vanishes
elsewhere. Thus, the conditional expectation annihilates $g_{v_i}$. It therefore
preserves $U(Z(G))$ and induces a contraction on $L_1(\mathcal F_G)/U(Z(G))$, as in
Corollary~\ref{cor:laakso-monotone}. These contractions give the partial-sum
projections of the stated basis.
\end{proof}

\begin{remark}
To express the basis constructed above as vertex measures in $\TC(G)$, extend each~$f_v$ by zero outside
$E(G_v)$. For $e\in E(G_v)$, \eqref{eq:fv-recursion} gives
$(f_v)_e=2^{p_v-p_e}$, so $Uf_v=2^{p_v}L\ind_{A_v}$ by~\eqref{eq:edge-isometry}.
Since $\partial f_v=\delta_{t_v}-\delta_{s_v}$ and $p_u=p_w=p_v$ at a series
node $v$ with children $u,w$, the map $Ux+U(Z(G))\mapsto\partial x$ from
$L_1(\mathcal F_G)/U(Z(G))$ to $\TC(G)$ maps the cosets of
the functions $\ind_{[0,1)}$ and $g_v$, defined for series nodes~$v$ in~\eqref{eq:series-node-contrast}, to positive scalar multiples of
\begin{equation*}
  \delta_t-\delta_s\qquad \text{and}\qquad 
  \delta_{t_u}-\frac{L_w}{L_v}\delta_{s_v}-\frac{L_u}{L_v}\delta_{t_v},
\end{equation*}
respectively, where $t_u$ is the vertex joining $G_u$ and $G_w$.
\end{remark}


\bibliographystyle{abbrv}%
\bibliography{bibliography}%

\end{document}